\documentclass{amsart}
\usepackage{amssymb}
\usepackage{mathtools}
\usepackage{url}
\usepackage[letterpaper,margin=1.2in]{geometry}

\numberwithin{equation}{section}
\theoremstyle{plain}
\newtheorem{theorem}[equation]{Theorem}
\newtheorem{lemma}[equation]{Lemma}
\newtheorem{corollary}[equation]{Corollary}
\newtheorem{proposition}[equation]{Proposition}
\newtheorem*{thmA}{Theorem A}
\newtheorem*{thmB}{Theorem B}
\theoremstyle{definition}
\newtheorem{definition}[equation]{Definition}
\theoremstyle{remark}
\newtheorem{remark}[equation]{Remark}
\newtheorem{example}[equation]{Example}

\newcommand{\N}{\mathbb{N}}
\newcommand{\C}{\mathbb{C}}
\newcommand{\K}{\mathbb{K}}
\newcommand{\cH}{\mathcal{H}}
\newcommand{\cp}{\rtimes_{\mathrm r}}
\newcommand{\id}{\mathrm{id}}
\newcommand{\Jr}{J_{\mathrm r}}
\newcommand{\Thr}{\Theta_{\mathrm r}}
\newcommand{\linf}{\ell^\infty}
\newcommand{\lt}{\mathrm{lt}}

\begin{document}

\title{Exactness of locally compact groups via ultraproducts}
\author{Zhengyu Fu}
\address{Graduate School of Mathematics, Kyushu University, Motooka 744,
Nishi-ku, Fukuoka 819-0395, Japan}
\email{canenblluba@gmail.com}

\begin{abstract}
We characterize exactness of locally compact groups in terms of
ultraproducts of crossed products. Let $G$ be a second countable locally
compact group, and let $A^\omega_\alpha$ be the continuous part of the
ultrapower of a $G$-C$^*$-algebra $(A,\alpha)$. We show that $G$ is exact in
the sense of Kirchberg and Wassermann if and only if the canonical
$*$-homomorphism $A^\omega_\alpha\cp G\to(A\cp G)^\omega$ exists for every
$(A,\alpha)$, and that it suffices to check this for $C_0(G)$ with the
action by left translation. If $G$ is exact, all these maps are injective.
Similarly, $G$ is C$^*$-exact if and only if the map exists for the compact
operators with the trivial action.
\end{abstract}

\maketitle

\section{Introduction}

A locally compact group $G$ is \emph{exact} in the sense of Kirchberg and
Wassermann \cite{KW99} if the reduced crossed product functor $-\cp G$
preserves short exact sequences, and \emph{C$^*$-exact} if
$C^*_{\mathrm r}(G)$ is exact. Exact groups are C$^*$-exact, and the converse
holds for discrete groups \cite[Theorem~5.2]{KW99}. For second
countable locally compact groups, Brodzki, Cave and Li \cite{BCL17} showed
that exactness is equivalent to amenability at infinity, and that it can be
read off from a single short exact sequence, which involves only $C_0(G)$
and the bounded left uniformly continuous functions on $G$. In this paper we
characterize exactness in terms of ultraproducts of crossed products, and
here, too, a single $G$-C$^*$-algebra turns out to be enough.

Throughout, $\omega$ is a fixed free ultrafilter on $\N$. For a
C$^*$-algebra $A$ let $\linf(A)=\linf(\N,A)$,
$C^\omega(A)=\{x\in\linf(A):\lim_{n\to\omega}\|x(n)\|=0\}$ and
$A^\omega=\linf(A)/C^\omega(A)$; we write $(x_n)_\omega$ for the class of
$(x_n)_n$. Let $\alpha$ be an action of a second countable locally compact
group $G$ on $A$. Since $\alpha$ does not induce a continuous action on
$A^\omega$ in general, we define
\[
A^\omega_\alpha=\linf_\alpha(A)/C^\omega_\alpha(A),\qquad
\linf_\alpha(A)=\{x\in\linf(A):s\mapsto\alpha^\infty_s(x)
\text{ is norm continuous}\},
\]
where $\alpha^\infty_s(x)(n)=\alpha_s(x(n))$ and
$C^\omega_\alpha(A)=C^\omega(A)\cap\linf_\alpha(A)$. Then
$A^\omega_\alpha$ carries a continuous action $\alpha^\omega$.

\begin{thmA}
For a second countable locally compact group $G$ the following are
equivalent:
\begin{enumerate}
\item $G$ is exact;
\item for every $G$-C$^*$-algebra $(A,\alpha)$ there is a $*$-homomorphism
$\Thr\colon A^\omega_\alpha\cp G\to(A\cp G)^\omega$ satisfying
$\Thr(x\otimes\varphi)=(x_n\otimes\varphi)_\omega$ for
$x=(x_n)_\omega\in A^\omega_\alpha$ with $(x_n)_n\in\linf_\alpha(A)$ and
$\varphi\in C_c(G)$;
\item such a $*$-homomorphism $\Thr$ exists for $C_0(G)$ with the action by
left translation.
\end{enumerate}
If these conditions hold, then $\Thr$ is injective for every
$G$-C$^*$-algebra $(A,\alpha)$.
\end{thmA}

In particular, $G$ is exact if and only if
$C_0(G)^\omega_{\lt}\cp G\subset \K(L^2(G))^\omega$ canonically, where $\lt$
denotes the action by left translation. Theorem~A follows from
Theorems~\ref{thm:inj} and~\ref{thm:conv}. That (3) implies exactness is deduced from
results of Kirchberg and Wassermann \cite[Proposition~3.2]{KW99} and of
Brodzki, Cave and Li \cite[Theorem~5.8]{BCL17}.

For discrete groups, the implication (1)$\Rightarrow$(2) and the injectivity
of $\Thr$ were proved in \cite{Fu26}, where we showed that
$A^\omega\cp\Gamma\subset(A\cp\Gamma)^\omega$ for every exact discrete group
$\Gamma$. As pointed out there, the argument does not extend directly to
non-discrete groups, because ultralimits do not satisfy a dominated
convergence theorem. We show that this obstruction disappears on the
continuous part, where equicontinuity allows one to interchange ultralimits
and integrals (Lemma~\ref{lem:interchange}).

For full crossed products no condition on $G$ is needed: the corresponding
map $\Theta\colon A^\omega_\alpha\rtimes G\to(A\rtimes G)^\omega$ always
exists (Theorem~\ref{thm:full}). It is injective if $G$ is amenable
(Corollary~\ref{cor:amenable}), which gives a new proof of a result of
\cite{Fu26} that does not use the strictly continuous part of
$(A\rtimes G)^\omega$ employed there.

C$^*$-exactness is characterized in the same way by trivial actions
(Theorem~\ref{thm:Cstar}).

\begin{thmB}
For a second countable locally compact group $G$ the following are
equivalent:
\begin{enumerate}
\item $G$ is C$^*$-exact;
\item $\Thr$ exists for every C$^*$-algebra with the trivial action;
\item $\Thr$ exists for $\K(\ell^2)$ with the trivial action.
\end{enumerate}
\end{thmB}

\section{Preliminaries}

\begin{lemma}\label{lem:interchange}
Let $K$ be a compact Hausdorff space and $(h_n)_n$ a uniformly bounded
sequence of real functions on $K$ which is equicontinuous, i.e.\ for every
$t\in K$ and $\varepsilon>0$ there is an open neighbourhood $V$ of $t$ with
$|h_n(s)-h_n(t)|<\varepsilon$ for all $s\in V$ and all $n$. Then
$h(t)=\lim_{n\to\omega}h_n(t)$ is continuous and
\[
\lim_{n\to\omega}\sup_{t\in K}|h_n(t)-h(t)|=0.
\]
In particular $\lim_{n\to\omega}\int_K h_n\,d\mu=\int_K h\,d\mu$ for every
Radon measure $\mu$ on $K$.
\end{lemma}

\begin{proof}
Let $\varepsilon>0$. For $t\in K$ choose an open neighbourhood $V_t$ as in
the hypothesis; then also
$|h(s)-h(t)|=\lim_{n\to\omega}|h_n(s)-h_n(t)|\le\varepsilon$ for
$s\in V_t$, which shows that $h$ is continuous. Choose $t_1,\dots,t_m$ with
$K=\bigcup_iV_{t_i}$, and let $S$ be the set of $n$ with
$|h_n(t_i)-h(t_i)|<\varepsilon$ for $i=1,\dots,m$; then $S\in\omega$. For
$n\in S$ and $s\in K$, pick $i$ with $s\in V_{t_i}$; then
\[
|h_n(s)-h(s)|\le|h_n(s)-h_n(t_i)|+|h_n(t_i)-h(t_i)|+|h(t_i)-h(s)|
<3\varepsilon.
\]
Hence $\sup_s|h_n(s)-h(s)|\le3\varepsilon$ for all $n$ in $S\in\omega$; as
$\varepsilon$ is arbitrary, $\lim_{n\to\omega}\sup_s|h_n(s)-h(s)|=0$. The
functions $h_n$ are continuous by equicontinuity, so the integrals make
sense, and $|\int h_n\,d\mu-\int h\,d\mu|\le\mu(K)\sup|h_n-h|$.
\end{proof}

\begin{corollary}\label{cor:interchange}
Let $f\colon G\to\linf(A)$ be a norm-continuous function with compact
support such that $f(s)\in C^\omega(A)$ for every $s\in G$. Then
\[
\lim_{n\to\omega}\int_G\|f(s)(n)\|\,ds=0.
\]
\end{corollary}

\begin{proof}
Let $K=\operatorname{supp}f$ and $h_n(s)=\|f(s)(n)\|$. Then
$|h_n(s)-h_n(t)|\le\|f(s)-f(t)\|_{\linf(A)}$, so $(h_n)$ is equicontinuous
and bounded on $K$, and $\lim_{n\to\omega}h_n(s)=0$ for every $s$. By
Lemma~\ref{lem:interchange}, $\lim_{n\to\omega}\sup_sh_n(s)=0$, and the
claim follows from $\int_Gh_n\,ds\le|K|\sup_sh_n(s)$.
\end{proof}

\section{The canonical homomorphism}

From now on $G$ is a second countable locally compact group and
$(A,\alpha)$ is a $G$-C$^*$-algebra. We write
$q\colon\linf(D)\to D^\omega$ for the quotient map of any C$^*$-algebra
$D$, $q_\alpha\colon\linf_\alpha(A)\to A^\omega_\alpha$ for the quotient
map, and $p_S(x)(n)=1_S(n)x(n)$ for the cut-down of $x\in\linf(D)$ by
$S\subset\N$; for a strictly increasing map $\sigma\colon\N\to\N$ we also
write $\sigma$ for the reindexing $x\mapsto x\circ\sigma$ of $\linf(D)$.
For $a\in A$ and $\varphi\in C_c(G)$, $a\otimes\varphi\in C_c(G,A)$ denotes
the function $s\mapsto\varphi(s)a$; these elements span dense subspaces of
$A\rtimes G$ and $A\cp G$, whose norms satisfy
$\|f\|_{\mathrm r}\le\|f\|_u\le\|f\|_1=\int_G\|f(s)\|\,ds$ for
$f\in C_c(G,A)$. For
$f\in C_c(G,\linf_\alpha(A))$ we put $f_n(s)=f(s)(n)$, so that
$f_n\in C_c(G,A)$. Since $f$ is continuous into $\linf(A)$
with its supremum norm, the family $(f_n)_n$ is equicontinuous.

\begin{lemma}\label{lem:J}
\begin{enumerate}
\item There are $*$-homomorphisms
\[
J_u\colon\linf_\alpha(A)\rtimes G\to\linf(A\rtimes G),\qquad
\Jr\colon\linf_\alpha(A)\cp G\to\linf(A\cp G)
\]
given by $J(f)=(f_n)_n$ on $C_c(G,\linf_\alpha(A))$.
\item $\Jr$ is isometric.
\item $J_u\bigl(C^\omega_\alpha(A)\rtimes G\bigr)\subset
C^\omega(A\rtimes G)$ and $\Jr\bigl(C^\omega_\alpha(A)\cp G\bigr)\subset
C^\omega(A\cp G)$.
\item For $S\subset\N$ and a strictly increasing $\sigma\colon\N\to\N$, the
maps $p_S$ and $\sigma$ restrict to equivariant $*$-endomorphisms of
$\linf_\alpha(A)$, and $J\circ(p_S\rtimes\id)=p_S\circ J$ and
$J\circ(\sigma\rtimes\id)=\sigma\circ J$ \textup{(}with $p_S\cp\id$ and
$\sigma\cp\id$ in the reduced case\textup{)}.
\end{enumerate}
\end{lemma}

\begin{proof}[Proof of \textup{(2)--(4)}]
(2) Let $\pi\colon A\to B(\cH)$ be faithful and nondegenerate. The reduced
norm is the norm in the regular representation $\tilde\pi\rtimes\tilde\lambda$
on $L^2(G,\cH)$,
\[
\bigl((\tilde\pi\rtimes\tilde\lambda)(f)\xi\bigr)(t)
=\int_G\pi\bigl(\alpha_{t^{-1}}(f(s))\bigr)\xi(s^{-1}t)\,ds,
\]
and it does not depend on the faithful representation. Define the faithful
representation $\Pi$ of $\linf_\alpha(A)$ on $\ell^2(\N,\cH)$ by
$\Pi(x)(\zeta_n)_n=(\pi(x(n))\zeta_n)_n$. The unitary
$W\colon L^2(G,\ell^2(\N,\cH))\to\ell^2(\N,L^2(G,\cH))$,
$(W\xi)_n(t)=\xi(t)_n$, satisfies
\[
W\,(\tilde\Pi\rtimes\tilde\lambda)(f)\,W^*
=\bigoplus_n(\tilde\pi\rtimes\tilde\lambda)(f_n)\qquad
(f\in C_c(G,\linf_\alpha(A))),
\]
as one sees by applying the coordinate projections, which commute with the
integral above, to vectors $\xi\in C_c(G,\ell^2(\N,\cH))$. Hence
$\|f\|_{\mathrm r}=\sup_n\|f_n\|_{\mathrm r}=\|\Jr(f)\|$.

(3) Let $f\in C_c(G,C^\omega_\alpha(A))$. Then $f$ is a norm-continuous
function into $\linf(A)$ with values in $C^\omega(A)$, and by
Corollary~\ref{cor:interchange},
\[
\lim_{n\to\omega}\|f_n\|_{\mathrm r}\le\lim_{n\to\omega}\|f_n\|_u
\le\lim_{n\to\omega}\|f_n\|_1
=\lim_{n\to\omega}\int_G\|f(s)(n)\|\,ds=0.
\]
Thus $J_u(f)\in C^\omega(A\rtimes G)$ and $\Jr(f)\in C^\omega(A\cp G)$.
Since $C_c(G,C^\omega_\alpha(A))$ is dense in $C^\omega_\alpha(A)\rtimes G$
(resp.\ in $C^\omega_\alpha(A)\cp G\subset\linf_\alpha(A)\cp G$), the claim
follows.

(4) The maps $p_S$ and $\sigma$ are contractive $*$-endomorphisms of
$\linf(A)$ commuting with each $\alpha^\infty_s$; hence they preserve
$\linf_\alpha(A)$ and are equivariant. For $f\in C_c(G,\linf_\alpha(A))$ we
have $(p_S\circ f)_n=1_S(n)f_n$ and $(\sigma\circ f)_n=f_{\sigma(n)}$, and
the identities extend by continuity.
\end{proof}

\begin{theorem}\label{thm:full}
There is a unique $*$-homomorphism
$\Theta\colon A^\omega_\alpha\rtimes_{\alpha^\omega}G\to
(A\rtimes_\alpha G)^\omega$ with $\Theta\circ(q_\alpha\rtimes\id)=q\circ
J_u$. For $x=(x_n)_\omega\in A^\omega_\alpha$ with
$(x_n)_n\in\linf_\alpha(A)$ and $\varphi\in C_c(G)$,
\[
\Theta(x\otimes\varphi)=(x_n\otimes\varphi)_\omega.
\]
\end{theorem}

\begin{proof}
The map $q_\alpha\rtimes\id\colon\linf_\alpha(A)\rtimes G\to
A^\omega_\alpha\rtimes G$ is surjective, and by the exactness of full
crossed products \cite[Chapter~3]{Wil07} its kernel is
$C^\omega_\alpha(A)\rtimes G$. By Lemma~\ref{lem:J}(3), $q\circ J_u$
vanishes on this kernel, so $\Theta$ is well defined. The element
$(x_n)_n\otimes\varphi\in C_c(G,\linf_\alpha(A))$ is mapped to
$x\otimes\varphi$ by $q_\alpha\rtimes\id$ and to $(x_n\otimes\varphi)_n$ by
$J_u$.
\end{proof}

\begin{definition}\label{def:Thr}
We say that $\Thr$ \emph{exists for $(A,\alpha)$} if there is a
$*$-homomorphism
\[
\Thr\colon A^\omega_\alpha\cp G\to(A\cp G)^\omega
\qquad\text{with}\qquad
\Thr\circ(q_\alpha\cp\id)=q\circ\Jr,
\]
equivalently, with $\Thr(x\otimes\varphi)=(x_n\otimes\varphi)_\omega$ for
$x$ and $\varphi$ as in Theorem~\ref{thm:full}.
\end{definition}

\section{Injectivity}

Recall that $G$ is \emph{exact} \cite{KW99} if the sequence
$0\to I\cp G\to B\cp G\to(B/I)\cp G\to0$ is exact for every
$G$-C$^*$-algebra $B$ and every $G$-invariant closed ideal $I$ of $B$; the
corresponding sequence of full crossed products is always exact
\cite[Chapter~3]{Wil07}.

\begin{theorem}\label{thm:inj}
Suppose that $G$ is exact. Then $\Thr$ exists for $(A,\alpha)$, and
$\Thr$ is injective.
\end{theorem}

\begin{proof}
The map $q_\alpha\cp\id$ is surjective, since its range is closed and
contains the elements $x\otimes\varphi$. Since $G$ is exact, its kernel is
$C^\omega_\alpha(A)\cp G$, on which $q\circ\Jr$ vanishes by
Lemma~\ref{lem:J}(3); hence $\Thr$ exists. Let
$z\in A^\omega_\alpha\cp G$ with $\Thr(z)=0$, and choose $y$ with
$(q_\alpha\cp\id)(y)=z$. Since $q(\Jr(y))=0$, for $\varepsilon>0$ the set
$S=\{n:\|\Jr(y)(n)\|<\varepsilon\}$ belongs to $\omega$. Since
$x-p_S(x)$ vanishes on $S\in\omega$ for every $x\in\linf_\alpha(A)$, we
have $q_\alpha\circ p_S=q_\alpha$, hence by functoriality
$(q_\alpha\cp\id)\circ(p_S\cp\id)=q_\alpha\cp\id$. Using
Lemma~\ref{lem:J}(2) and (4),
\[
\|z\|=\|(q_\alpha\cp\id)(p_S\cp\id)(y)\|\le\|(p_S\cp\id)(y)\|
=\|p_S\Jr(y)\|=\sup_{n\in S}\|\Jr(y)(n)\|\le\varepsilon.
\]
As $\varepsilon$ was arbitrary, $z=0$.
\end{proof}

\begin{remark}
For discrete $G$, Kirchberg--Wassermann exactness is equivalent to
C$^*$-exactness \cite[Theorem~5.2]{KW99}, so the
hypothesis of \cite[Theorem~3.2]{Fu26} agrees with that of
Theorem~\ref{thm:inj} and guarantees that $-\cp G$ preserves short exact
sequences.
\end{remark}

\begin{corollary}\label{cor:amenable}
If $G$ is amenable, then the map $\Theta$ of Theorem~\ref{thm:full} is
injective; thus $A^\omega_\alpha\rtimes_{\alpha^\omega}G\subset
(A\rtimes_\alpha G)^\omega$.
\end{corollary}

\begin{proof}
For amenable $G$ the full and reduced crossed products of $A$,
$\linf_\alpha(A)$ and $A^\omega_\alpha$ coincide, so that $J_u=\Jr$ and
$\Theta=\Thr$, and $G$ is exact. Hence the claim follows from
Theorem~\ref{thm:inj}.
\end{proof}

\section{Exactness and the existence of $\Theta_{\mathrm r}$}

In this section we prove the converse of Theorem~\ref{thm:inj} in a stronger
form: it suffices that $\Thr$ exists for one particular $G$-C$^*$-algebra.
Together with Theorem~\ref{thm:inj} this proves Theorem~A. For a
C$^*$-algebra $D$ let $c_0(D)\subset\linf(D)$ be the ideal of sequences
converging to $0$.

\begin{lemma}\label{lem:c0}
\begin{enumerate}
\item $c_0(A)$ is an $\alpha^\infty$-invariant closed ideal of
$\linf_\alpha(A)$, and $c_0(A)\subset C^\omega_\alpha(A)$.
\item Let $\iota\colon c_0(A)\cp G\to\linf_\alpha(A)\cp G$ be induced by
the inclusion. Then $\Jr\bigl(\iota(c_0(A)\cp G)\bigr)=c_0(A\cp G)$.
\end{enumerate}
\end{lemma}

\begin{proof}[Proof of \textup{(2)}]
By Lemma~\ref{lem:J}(1),(2) and functoriality, $\Jr\circ\iota$ is an
isometric $*$-homomorphism, and $\Jr(\iota(f))=(f_n)_n$ for
$f\in C_c(G,c_0(A))$.

Let $f\in C_c(G,c_0(A))$ with support $K$ and let
$\varepsilon>0$. The set $f(K)$ is compact in $c_0(A)$, so it is covered
by finitely many balls of radius $\varepsilon$ with centres
$y_1,\dots,y_m\in c_0(A)$; choose $N$ with $\|y_j(n)\|<\varepsilon$ for
$n>N$ and all $j$. Then $\|f(s)(n)\|<2\varepsilon$ for $s\in K$ and $n>N$,
hence
\[
\|f_n\|_{\mathrm r}\le\|f_n\|_1=\int_K\|f(s)(n)\|\,ds\le2\varepsilon|K|
\qquad(n>N).
\]
Thus $\Jr(\iota(f))\in c_0(A\cp G)$.

Conversely, let $w=(w_n)_n\in c_0(A\cp G)$ and $\varepsilon>0$.
Choose $N$ with $\|w_n\|\le\varepsilon$ for $n>N$, choose
$f_n\in C_c(G,A)$ with $\|w_n-f_n\|_{\mathrm r}\le\varepsilon$ for
$n\le N$, and put $f_n=0$ for $n>N$. Define $f\colon G\to\linf(A)$ by
$f(s)(n)=f_n(s)$. Only finitely many coordinates are non-zero, each of
them continuous with compact support, so $f\in C_c(G,c_0(A))$, and
$\Jr(\iota(f))=(f_n)_n$. Hence
$\|w-\Jr(\iota(f))\|=\sup_n\|w_n-f_n\|_{\mathrm r}\le\varepsilon$. As
$\varepsilon$ is arbitrary and the range of the isometry $\Jr\circ\iota$ is
closed, $w\in\Jr(\iota(c_0(A)\cp G))$.
\end{proof}

Recall that $A$ acts on $A\cp G$ by multipliers, $(af)(s)=af(s)$ for
$a\in A$ and $f\in C_c(G,A)$, and that $ay\in I\cp G$ for $y\in A\cp G$ if
$a$ belongs to an invariant closed ideal $I$ of $A$.
Also note that, since $q_\alpha\cp\id$ is surjective,
\[
\Thr\text{ exists for }(A,\alpha)\iff
\ker(q_\alpha\cp\id)\subset\ker(q\circ\Jr).
\]

Let $C_b^{lu}(G)$ be the C$^*$-algebra of all bounded continuous functions
$f$ on $G$ for which $s\mapsto\lt_s(f)$ is norm continuous, where
$\lt_s(f)(t)=f(s^{-1}t)$. Then $(C_b^{lu}(G),\lt)$ is a $G$-C$^*$-algebra
containing $C_0(G)$ as an invariant closed ideal. By a theorem of
Brodzki, Cave and Li \cite[Theorem~5.8]{BCL17}, $G$ is exact if and only if
the sequence
\[
0\to C_0(G)\cp G\to C_b^{lu}(G)\cp G\to
\bigl(C_b^{lu}(G)/C_0(G)\bigr)\cp G\to0
\]
is exact.

\begin{theorem}\label{thm:conv}
The following are equivalent:
\begin{enumerate}
\item $G$ is exact;
\item $\Thr$ exists for every $G$-C$^*$-algebra $(A,\alpha)$;
\item $\Thr$ exists for $(C_0(G),\lt)$.
\end{enumerate}
\end{theorem}

\begin{proof}
(1)$\Rightarrow$(2) is Theorem~\ref{thm:inj}, and (2)$\Rightarrow$(3) is
clear. For (3)$\Rightarrow$(1), assume that $G$ is not exact, and put
$C_b^{lu}=C_b^{lu}(G)$. Then the above sequence is not exact. Let
$\pi\colon\linf_{\lt}(C_b^{lu})\to\linf_{\lt}(C_b^{lu})/c_0(C_b^{lu})$ be the quotient map, where
$\linf_{\lt}(C_b^{lu})/c_0(C_b^{lu})$ carries the induced action. By
\cite[Proposition~3.2]{KW99}, the sequence
\[
0\to c_0(C_b^{lu})\cp G\xrightarrow{\ \iota\ }\linf_{\lt}(C_b^{lu})\cp G
\xrightarrow{\ \pi\cp\id\ }(\linf_{\lt}/c_0)\cp G\to0
\]
is not exact. As $\iota$ is injective, $\pi\cp\id$ is surjective and
$(\pi\cp\id)\circ\iota=0$, there is
\[
y\in\ker(\pi\cp\id)\setminus\iota\bigl(c_0(C_b^{lu})\cp G\bigr).
\]
Then $\Jr(y)\notin c_0(C_b^{lu}\cp G)$: otherwise, by Lemma~\ref{lem:c0}(2),
$\Jr(y)=\Jr(\iota(w))$ for some $w\in c_0(C_b^{lu})\cp G$, and the injectivity of
$\Jr$ gives $y=\iota(w)$, a contradiction. Hence for some $\delta>0$ the set
$\{n:\|\Jr(y)(n)\|\ge\delta\}$ is infinite. Enumerating it increasingly gives
a strictly increasing $\sigma\colon\N\to\N$ with
$\|\Jr(y)(\sigma(k))\|\ge\delta$ for all $k$.

Next we cut down to $C_0(G)$. Fix $h\in C_c(G)$ with $h\ge0$ and
$\int_Gh(s)\,ds=1$ and compact sets $K_1\subset K_2\subset\cdots$ whose
interiors cover $G$, and put $u_m(t)=\int_Gh(s)1_{K_m}(s^{-1}t)\,ds$. Then
$u_m\in C_c(G)$, $0\le u_m\le1$, $u_m\to1$ pointwise, and
$\|\lt_s(u_m)-\lt_t(u_m)\|\le\|\lt_s(h)-\lt_t(h)\|_1$ for all $m$. The
algebra $C_b^{lu}\cp G$ is faithfully represented on $L^2(G)$, where
$C_b^{lu}$ acts by multiplication \cite[Proposition~4.9]{BCL17}. By dominated
convergence, $u_m\to1$ strongly on $L^2(G)$, so for every $k$ there is $m_k$
with $\|u_{m_k}\Jr(y)(\sigma(k))\|\ge\delta/2$. By
equicontinuity, $a=(u_{m_k})_k$ belongs to $\linf_{\lt}(C_0(G))$. Put
$z=a\,(\sigma\cp\id)(y)\in\linf_{\lt}(C_0(G))\cp G$.

Since $\sigma(k)\ge k$, Lemma~\ref{lem:c0}(1) gives
$\sigma(c_0(C_b^{lu}))\subset c_0(C_b^{lu})\subset C^\omega_{\lt}(C_b^{lu})=\ker q_{\lt}$. Hence
the equivariant $*$-homomorphism
$q_{\lt}\circ\sigma\colon\linf_{\lt}(C_b^{lu})\to (C_b^{lu})^\omega_{\lt}$
(Lemma~\ref{lem:J}(4)) factors as $\rho\circ\pi$ for a $*$-homomorphism
$\rho\colon\linf_{\lt}/c_0\to (C_b^{lu})^\omega_{\lt}$, which is equivariant since
$\pi$ is an equivariant surjection. As $C_0(G)^\omega_{\lt}$ is an invariant
closed ideal of $(C_b^{lu})^\omega_{\lt}$, we may compute in $(C_b^{lu})^\omega_{\lt}\cp G$, and
by functoriality
\[
(q_{\lt}\cp\id)(z)=q_{\lt}(a)\bigl((q_{\lt}\circ\sigma)\cp\id\bigr)(y)
=q_{\lt}(a)(\rho\cp\id)\bigl((\pi\cp\id)(y)\bigr)=0.
\]
On the other hand, $\Jr(z)(k)=u_{m_k}\Jr(y)(\sigma(k))$ by
Lemma~\ref{lem:J}(4), so
\[
\|q(\Jr(z))\|=\lim_{k\to\omega}\|u_{m_k}\Jr(y)(\sigma(k))\|\ge\delta/2>0.
\]
Hence $z\in\ker(q_{\lt}\cp\id)\setminus\ker(q\circ\Jr)$, so $\Thr$ does
not exist for $(C_0(G),\lt)$.
\end{proof}

\begin{remark}
If $G$ is compact, then $C(G)\xrightarrow{\sim}C(G)^\omega_{\lt}$
(surjectivity is immediate from Lemma~\ref{lem:interchange}), and $\Thr$ is the
canonical embedding $\K(L^2(G))\hookrightarrow \K(L^2(G))^\omega$. Thus
Theorem~\ref{thm:conv} recovers the exactness of compact groups.
\end{remark}

Let $G$ be a second countable locally compact abelian group with dual
group $\hat G$, and write $\langle s,\gamma\rangle=\gamma(s)$. Let
$(A\rtimes G)^\omega_{\hat\alpha}$ be the continuous part of
$(A\rtimes G)^\omega$ for the dual action
$\hat\alpha_\gamma(f)(s)=\langle s,\gamma\rangle f(s)$. For discrete $G$,
$\Theta$ is an isomorphism onto $(A\rtimes G)^\omega_{\hat\alpha}$, but not
for the circle group \cite[Theorem~4.6 and Proposition~4.2]{Fu26}. We show
that $\Theta$ is not surjective for any non-discrete $G$, already for
$A=\C$.

\begin{proposition}\label{prop:abelian}
Let $G$ be a non-discrete second countable locally compact abelian group
and $\tau$ the trivial action on $\C$. Then there is
$y\in(C^*(G))^\omega_{\hat\tau}$ with $\|y-\Theta(z)\|\ge1$ for all
$z\in C^*(G)=\C^\omega_\tau\rtimes G$.
\end{proposition}

\begin{proof}
Here $\C^\omega=\C$, and $\Theta(z)=(z)_\omega$ is the class of the
constant sequence. Under the Fourier transform $C^*(G)\cong C_0(\hat G)$,
the dual action becomes translation,
$\mathrm{lt}_\gamma(h)(\chi)=h(\gamma^{-1}\chi)$, since
$\langle s,\gamma\rangle\overline{\langle s,\chi\rangle}
=\overline{\langle s,\gamma^{-1}\chi\rangle}$; so it suffices to prove the
claim for $(C_0(\hat G),\mathrm{lt})$. As $G$ is not discrete, $\hat G$ is not
compact; it is second countable, hence
$\sigma$-compact, because $C_0(\hat G)\cong C^*(G)$ is separable. Choose
compact sets $L_1\subset L_2\subset\cdots$ with
$L_m\subset\operatorname{int}L_{m+1}$ and $\bigcup_mL_m=\hat G$, and
$h\in C_c(\hat G)$ with $0\le h\le1=\|h\|_\infty$ and support $K$. Since
$L_mK^{-1}$ is compact, there is $\chi_m\notin L_mK^{-1}$, i.e.\
$\chi_mK\cap L_m=\emptyset$. Put $h_m=\mathrm{lt}_{\chi_m}(h)$, supported in
$\chi_mK$. As translations commute,
$\|\mathrm{lt}_\gamma(h_m)-\mathrm{lt}_{\gamma'}(h_m)\|
=\|\mathrm{lt}_\gamma(h)-\mathrm{lt}_{\gamma'}(h)\|$, which tends to $0$ as
$\gamma\to\gamma'$ uniformly in $m$; thus
$(h_m)_m\in\linf_{\mathrm{lt}}(C_0(\hat G))$ and $y=(h_m)_\omega$ lies in
the continuous part. Let $g\in C_0(\hat G)$ and $\varepsilon>0$. The set
$L=\{|g|\ge\varepsilon\}$ is compact, hence contained in some $L_{m_0}$,
and for $m\ge m_0$ we have $\chi_mK\cap L=\emptyset$, so
\[
\|h_m-g\|_\infty\ge\sup_{\chi\in\chi_mK}\bigl(h_m(\chi)-|g(\chi)|\bigr)
\ge1-\varepsilon.
\]
Hence $\|y-(g)_\omega\|=\lim_{m\to\omega}\|h_m-g\|\ge1-\varepsilon$.
\end{proof}

\begin{remark}
Proposition~\ref{prop:abelian} extends to every unital $G$-C$^*$-algebra
$(A,\alpha)$. Indeed, an $\alpha$-invariant state $\psi$ on $A$
(Markov--Kakutani) gives, via its covariant GNS representation, a
contraction $E\colon A\rtimes G\to C^*(G)$, $f\mapsto\psi\circ f$, with
$E(1\otimes k)=k$. As $E^\omega$ maps $\Theta(A^\omega_\alpha\rtimes G)$ into
the constant sequences, $y=(1\otimes k_m)_\omega$ satisfies
$\|y-\Theta(z)\|\ge\|(k_m)_\omega-E^\omega\Theta(z)\|\ge1$, where
$(k_m)_\omega$ is the element of Proposition~\ref{prop:abelian}.
\end{remark}

\section{C$^*$-exactness}

For a trivial action $\tau$ we have $\linf_\tau(A)=\linf(A)$,
$C^\omega_\tau(A)=C^\omega(A)$ and $A^\omega_\tau=A^\omega$. By the canonical
isomorphism of $B\rtimes_{\tau,\mathrm r}G$ onto the minimal tensor product
$B\otimes C^*_{\mathrm r}(G)$, the map $q_\tau\cp\id$ becomes $q\otimes\id$,
and $\Jr$ becomes
the canonical map $\linf(A)\otimes C^*_{\mathrm r}(G)\to\linf(A\otimes C^*_{\mathrm r}(G))$,
$x\otimes c\mapsto(x_n\otimes c)_n$.

\begin{theorem}\label{thm:Cstar}
The following are equivalent:
\begin{enumerate}
\item $G$ is C$^*$-exact;
\item $\Thr$ exists for $(A,\tau)$ for every C$^*$-algebra $A$;
\item $\Thr$ exists for $(\K(\ell^2),\tau)$.
\end{enumerate}
\end{theorem}

\begin{proof}
(1)$\Rightarrow$(2). The proof of Theorem~\ref{thm:inj} uses the exactness of
$G$ only to see that $\ker(q_\alpha\cp\id)=C^\omega_\alpha(A)\cp G$. For
$\alpha=\tau$ this kernel is $\ker(q\otimes\id)$, which equals
$C^\omega(A)\otimes C^*_{\mathrm r}(G)$ as $C^*_{\mathrm r}(G)$ is exact; the rest of that proof applies.

(2)$\Rightarrow$(3) is clear.

(3)$\Rightarrow$(1). Let $I$ be a closed ideal of a C$^*$-algebra $B$ with
quotient map $\pi\colon B\to B/I$, and let $x\in B\otimes C^*_{\mathrm r}(G)$
with $(\pi\otimes\id)(x)=0$; we have to show that
$x\in I\otimes C^*_{\mathrm r}(G)$. As the minimal tensor product is
injective, we may assume that $B$ is separable and $B\subset B(\ell^2)$. Let
$(e_n)_n$ be an approximate unit of $I$ with $0\le e_n\le1$, and choose
finite rank projections $p_n\in\K(\ell^2)$ with
$\|((1-e_n)\otimes1)x\|\le2\|(p_n(1-e_n)\otimes1)x\|$. The complete
contraction
\[
\varphi\colon B\to\linf(\K),\qquad\varphi(b)=(p_n(1-e_n)b)_n,
\]
maps $I$ into $c_0(\K)\subset\ker q$. Hence $q\circ\varphi$ factors through
$\pi$ by a complete contraction $B/I\to\K^\omega$, and
$(q\otimes\id)(\varphi\otimes\id)(x)=0$. By (3),
$(\varphi\otimes\id)(x)\in\ker(q\circ\Jr)$, that is,
$\lim_{n\to\omega}\|(p_n(1-e_n)\otimes1)x\|=0$. Therefore
$\lim_{n\to\omega}\|x-(e_n\otimes1)x\|=0$, and
$x\in I\otimes C^*_{\mathrm r}(G)$ because
$(e_n\otimes1)x\in I\otimes C^*_{\mathrm r}(G)$ for all $n$.
\end{proof}

\begin{example}
Let $G=N\rtimes H$ with $N$ C$^*$-exact and $H$ exact, and let $\beta$ be
the action of $H$ on $C^*_{\mathrm r}(N)$ induced by conjugation. As
$C^*_{\mathrm r}(G)\cong C^*_{\mathrm r}(N)\rtimes_{\beta,\mathrm r}H$,
\cite[Corollary~3.3]{Fu26} and Theorem~\ref{thm:inj} give natural embeddings
\[
\K(\ell^2)^\omega\otimes C^*_{\mathrm r}(G)\cong(\K(\ell^2)^\omega\otimes C^*_{\mathrm r}(N))\rtimes_{\mathrm r}H
\subset(\K(\ell^2)\otimes C^*_{\mathrm r}(N))^\omega_\beta\rtimes_{\mathrm r}H
\subset(\K(\ell^2)\otimes C^*_{\mathrm r}(G))^\omega.
\]
Thus $G$ is C$^*$-exact.
\end{example}

\bigskip
\noindent\textbf{Conclusion.} We have given a criterion for exactness of
general second countable locally compact groups in terms of ultraproducts of
crossed products. Together with Theorem~\ref{thm:Cstar}, it provides an
ultraproduct approach to the relation between exactness and C$^*$-exactness.

\vspace{2\baselineskip}
\noindent\textbf{Acknowledgements.} The author thanks Toshihiko Masuda for
valuable comments and discussion.

\noindent\textbf{Declarations:}

\noindent\textbf{AI Statement.} This paper is based on the author's previous
work \cite{Fu26} and an unpublished draft of the author. The main ideas,
mathematical arguments and proofs were developed and written by the author.
Claude (Anthropic) was used for language editing and mathematical assistance,
including identifying logical gaps and suggesting repairs. In particular,
the construction of the sequences used in the proofs of
Theorem~\ref{thm:conv} and Proposition~\ref{prop:abelian} originated in
suggestions generated by Claude Sonnet. The author has
checked the construction of these sequences and takes full responsibility for
its mathematical correctness.

\end{document}